\documentclass[twocolumn]{autart}
\usepackage{amsmath,amssymb,bm,mathrsfs,mathtools}
\usepackage{graphicx}
\usepackage{xcolor}
\usepackage{enumitem}
\usepackage{tikz}
\usetikzlibrary{positioning,arrows.meta}

\makeatletter\@ifundefined{c@part}{\newcounter{part}}{}\makeatother
\usepackage[hidelinks]{hyperref}

\newcommand{\R}{\mathbb{R}}
\newcommand{\E}{\mathbb{E}}
\newcommand{\T}{\mathbb{T}}
\newcommand{\Law}{\mathcal{L}}
\newcommand{\Pcal}{\mathcal{P}}
\newcommand{\F}{\mathcal{F}}
\newcommand{\potential}[1][\mu]{\dot{H}^1_{#1}}
\newcommand{\rieszmap}[1][\mu]{\mathcal{I}_{#1}}
\newcommand{\Ent}{\operatorname{Ent}}
\newcommand{\Wtwo}{\operatorname{W}_2}
\newcommand{\Wone}{\operatorname{W}_1}

\makeatletter
\def\ps@copyright{\let\@mkboth\@gobbletwo
  \def\@oddhead{}\let\@evenhead\@oddhead
  \def\@oddfoot{}\let\@evenfoot\@oddfoot}
\makeatother

\begin{document}

\begin{frontmatter}

\title{Mean-field feedback control on $N$-agent swarms: long-time local stabilization guarantees}

\author[ICL]{Dante Kalise}\ead{d.kalise-balza@ic.ac.uk},
\author[ICL]{Lucas M. Moschen}\ead{lmm122@ic.ac.uk},
\author[ICL]{Grigorios A. Pavliotis}\ead{pav@ic.ac.uk}

\address[ICL]{Department of Mathematics, Imperial College London, London, UK}


\begin{abstract}
    Mean-field control defines a control law for large populations by considering the continuum model.
    In practice, however, only the agents are observed, whereas the law designed on this model uses their density.
    We study how to implement the control law for noisy interacting agents on a periodic domain whose mean-field limit is a Wasserstein gradient flow, using a finite-rank feedback control that locally stabilizes a chosen stationary state of the McKean--Vlasov equation at any prescribed rate $\delta > 0$.
    The feedback is evaluated through finitely many empirical moments of the agents' positions, so no density is estimated.
    We prove that, for initial configurations near the target, the expected squared Wasserstein distance between the empirical measure and the target decays at any rate below the designed closed-loop spectral gap until it reaches the sampling error, and stays at this level on time horizons exponentially long in the number of agents.
    The guarantee persists, with an additional term quadratic in the perturbation size, under bounded errors in the empirical moments, bounded disturbances and bounded model mismatch.
    Simulations of an unstable ring formation and of bounded-confidence opinion dynamics illustrate the result, including comparisons with a feedback based on kernel density estimation and with an open-loop optimal control.
\end{abstract}

\end{frontmatter}

\section{Introduction}

Large populations of interacting agents arise in many systems, such as swarm robotics~\cite{ElamvazhuthiBerman2020}, bacterial populations shaped by light~\cite{Frangipane2018,MassanaCid2022}, and opinion dynamics~\cite{HegselmannKrause2002}.
Since the dimension of the state of these systems grows with the number $N$ of agents, control laws for them are often designed at the mean-field level, namely a continuum equation, independent of $N$, for a density that approximates the empirical measure of the agents~\cite{Sznitman1991,ChaintronDiez2022}.
Applications include swarm transport~\cite{ZhengHanLin2022}, density regulation~\cite{ElamvazhuthiBerman2024,Sinigaglia2025Automatica,CuiLi2024Automatica}, leader--follower control~\cite{Maffettone2025TAC}, and shepherding~\cite{DiLorenzo2025EJC}.
The resulting control still has to be implemented at the individual level.
However, the agents need not inherit stability, convergence, or optimality guarantees from the mean-field model, because the empirical measure never coincides with the mean-field density.
The control is therefore evaluated on an approximation of this density, for instance a kernel density estimate~\cite{ErenAcikmese2017,ZhengHanLin2022,DiLorenzo2025EJC}, so the closed-loop particle system differs from the closed-loop mean-field equation for which the guarantees are proved.
For instance, \cite{KrishnanMartinez2018} proves that the continuum density converges to the target and they propose a consistent discretization to implement their control law on the agents, but leave its convergence open.
For agents moving between finitely many bins, the final bin proportions converge in probability to the target as the number of agents grows~\cite{BandyopadhyayChungHadaegh2017,CuiLi2024Automatica}.
For the leader--follower controller of~\cite{Maffettone2025TAC}, in contrast, the authors note that a convergence proof for finite swarms is still missing.
Similarly, the recent paper~\cite{MaffettoneCarnevaleNotarstefanoBernardo2026} proves convergence of a mean-field feedback optimization scheme at the density level, under stability assumptions, but its deployment on finite swarms is studied only numerically.

\begin{figure*}[t]
    \centering
    \begin{tikzpicture}[
        font=\scriptsize, x=1mm, y=1mm,
        box/.style={draw, 
                    rounded corners=2pt, 
                    align=flush center, 
                    inner xsep=2pt, 
                    inner ysep=3pt, 
                    text width=#1, 
                    minimum height=13mm
                    },
        result/.style={box=#1, 
                       fill=black!6},
        flow/.style={-{Stealth[length=1.8mm]}, 
                     semithick},
        off/.style={-{Stealth[length=1.6mm]}, 
                    densely dashed},
        rel/.style={-{Stealth[length=1.8mm]}, 
                    double, 
                    double distance=1.2pt, 
                    semithick},
        lbl/.style={font=\scriptsize, 
                    inner sep=1pt},
        zone/.style={font=\scriptsize\bfseries, 
                     inner sep=0pt},
    ]
    
    \def\colA{18.5}\def\colB{60.0}\def\colC{103.75}\def\colD{152.75}
    \def\rowA{0}\def\rowB{-21}

    \node[box=35.5mm] (model) at (\colA,\rowA) {\textbf{Model and target}\\[1pt]
        Fix $V$, $W$, $\sigma$, $\bar\mu$, and $\delta > 0$};
    \node[box=35.5mm] (hess) at (\colB,\rowA) {\textbf{Hessian of $\F$ at $\bar\mu$} \\ [1pt]
        Find $A e_k = \lambda_k e_k$~\eqref{eq:A-eigenpairs} \\
        for $e_j$ if $\lambda_j \le \delta$};
    \node[box=40mm] (lqr) at (\colC,\rowA) {\textbf{LQR design}~\eqref{eq:pi-modewise} \\ [1pt]
        Solving a Riccati equation,  \\
        we get $\Pi e_j = \pi_j e_j$};
    \node[result=46mm] (mf) at (\colD,\rowA) {\textbf{Mean-field closed loop}~\eqref{eq:closed-loop-MV-SDE} \\ [1pt]
        the density $\mu_t$ converges to $\bar\mu$ \\
        at rate $\delta > 0$ (Prop.~\ref{prop:local})};
    \draw[flow] (model) -- (hess);
    \draw[flow] (hess) -- (lqr);
    \draw[flow] (lqr) -- (mf);
    
    \node[box=35.5mm] (agents) at (\colA,\rowB) {\textbf{Controlled $N$ agents} \\ [1pt]
        $\begin{aligned}dX^i_t ={}& \bigl(b(X^i_t,\mu^N_t) + u^i_t\bigr)\,dt\\ &+ \sqrt{2\sigma}\,dB^i_t\end{aligned}$};
    \node[box=35.5mm] (moments) at (\colB,\rowB) {\textbf{$m$ empirical moments} \\ [1pt]
        $z_j(\mu^N_t) = \frac{1}{N} \sum_{k=1}^N e_j(X^k_t)$ \\ [1pt]
        broadcast to all agents};
    \node[box=40mm] (input) at (\colC,\rowB) {\textbf{Input of agent $i$}~\eqref{eq:implemented-feedback} \\ [1pt]
        $u^i_t = -\sum_{j} \pi_j\, z_j(\mu^N_t)\, \nabla e_j(X^i_t)$};
    \node[result=46mm] (agentthm) at (\colD,\rowB) {\textbf{$N$-agent closed loop} \\ [1pt]
        same rate $\delta$ for $t\le e^{cN}$, \\
        with sampling term $O(\beta_d(N))$};
    \draw[flow] (agents) -- (moments);
    \draw[flow] (moments) -- (input);
    \draw[flow] (input.south) -- ++(0,-6) -| node[lbl, pos=0.25, above=1pt] {inputs $u^1_t, \dots, u^N_t$ of all agents} (agents.south);
    
    \draw[off] (hess) -- node[lbl, right=1pt] {$e_j$} (moments);
    \draw[off] (lqr) -- node[lbl, right=1pt] {$\pi_j$, $\nabla e_j$} (input);
    \draw[rel] (mf) -- node[lbl, right=2pt] {Thm.~\ref{thm:main}} (agentthm);
    
    \node[zone, anchor=south west] at ([yshift=1.5mm]model.north west) {Offline computations on the mean-field model};
    \node[zone, anchor=south west] at ([yshift=1.5mm]agents.north west) {Online implementation on the agents};
    \end{tikzpicture}
    \caption{{\bf Design and implementation of the feedback control.}}
    \label{fig:diagram}
\end{figure*}
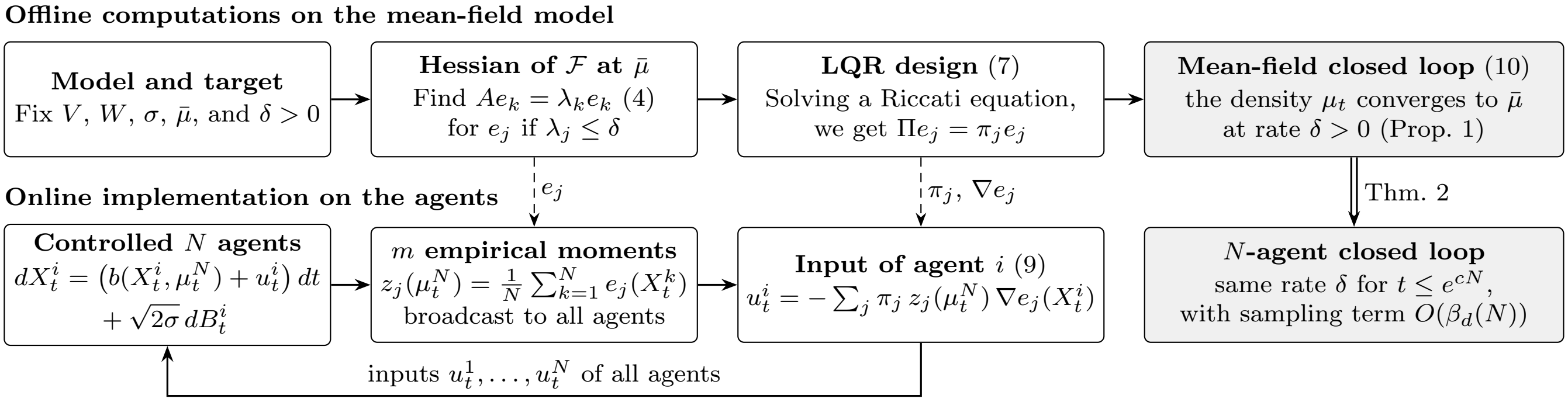

The lack of such guarantees matters even more when the desired state for the agents is an unstable equilibrium of the continuum model.
For instance, ring patterns in swarming models are unstable for many interaction functions~\cite{Bertozzi2015Rings,Balague2013}, and small perturbations of the uniform state of noisy opinion dynamics grow into clusters at low noise levels~\cite{GarnierPapanicolaouYang2017}.
Such unstable states have been stabilized numerically by receding-horizon control of the mean-field equation~\cite{BicegoKalisePavliotis2024} and feedback control~\cite{KMP_SICON}.
We ask whether such a stabilization, and its decay rate, persist when a mean-field feedback is applied to the $N$ agents over long times.
We answer this question for noisy interacting agents on the $d$-dimensional torus $\T^d$ whose mean-field equation is the McKean--Vlasov equation, the Wasserstein gradient flow of a free energy $\F$~\cite{JordanKinderlehrerOtto1998,CarrilloMcCannVillani2003,CarrilloGvalaniPavliotisSchlichting2020}.
For a stationary state $\bar\mu$ of this equation, we constructed in~\cite{KMP_SICON,KMP_convex} a finite-rank feedback control from the Wasserstein Hessian of $\F$ at $\bar\mu$, which locally stabilizes $\bar\mu$ at a prescribed rate $\delta > 0$.
Here, we apply this feedback control to the $N$ agents (see Fig.~\ref{fig:diagram}) and prove a long-time propagation-of-chaos estimate for the closed-loop particle system.

We summarize our contributions as follows.
First, the feedback control does not estimate the density and uses only $m$ empirical moments of the agents' positions.
Second, near $\bar\mu$, the expected squared Wasserstein distance between the empirical measure and $\bar\mu$ decays at any rate below the designed closed-loop spectral gap down to the order of the sampling error of $N$ independent points~\cite{FournierGuillin2015}, and stays at this level for times exponentially long in $N$.
Third, this guarantee persists under bounded errors in the empirical moments, disturbances, and model mismatch, with an additional term quadratic in the perturbation size.
Fourth, in simulations of opinion dynamics, the feedback attains the designed rate and the predicted error level, and keeps the target where an open-loop optimal control loses it.
In simulations of an unstable ring formation~\cite{Bertozzi2015Rings}, four moments are enough to suppress the unstable eigendirections, and our approach performs comparably to a tuned density feedback adapted from~\cite{ZhengHanLin2022} at similar control effort.

The designs cited above establish convergence of the closed-loop mean-field equation~\cite{ZhengHanLin2022,ElamvazhuthiBerman2024,Maffettone2025TAC,DiLorenzo2025EJC}. 
In these models, the agents whose density is controlled do not interact directly. 
~\cite{ZhengHanLin2022} also proves local input-to-state stability of the closed-loop equation with respect to density estimation errors.
For finite populations, results in mean-field games and mean-field control show that the $N$-agent strategies are nearly optimal as $N$ grows, for linear-quadratic problems~\cite{HuangCainesMalhame2007,HuangCainesMalhame2012,WangZhangZhang2020Automatica} or on finite horizons~\cite{FornasierSolombrino2014,Lacker2017}.
They therefore leave our question open for nonlinear interacting agents over long times.
Closer to our implementation, controllers driven by statistical moments of the population have been designed for leader--follower crowds~\cite{YangDimarogonasHu2015} and for predictive control~\cite{AlbiHertyKaliseSegala2022}, and broadcast control steers agents with a signal common to all of them~\cite{AzumaYoshimuraSugie2011}.
On the probabilistic side, uniform-in-time propagation of chaos holds under convexity or small-interaction assumptions~\cite{Durmus2020,Delgadino2023} and under uniform functional inequalities~\cite{Guillin2022,Monmarche2026Equivalence}, and a uniform-in-time weak error holds under stability assumptions on the linearized mean-field dynamics~\cite{DelarueTse2024}.
These assumptions need not hold near a target that is only locally stabilized.
Without them, particles have recently been shown to remain near a linearly stable equilibrium of the mean-field equation for times exponentially long in $N$ on $\R^d$~\cite{Monmarche2025Exit,ChanAshingCormier2026}.
On the torus, for the mean-field Langevin descent--ascent dynamics of two populations, \cite[Thm.~2]{SeoEtAl2026} show that the expected Wasserstein distance to the Nash equilibrium decays exponentially down to the sampling error on such horizons, and~\cite{MonmarcheReygner2026} give local convergence rates near one of several stationary solutions.
In all these works the equilibrium is stable without control.
Our proof follows the strategy of~\cite[Sec.~4]{SeoEtAl2026}, which compares the particles with the mean-field flow on successive time blocks and restarts the comparison at the end of each block.
What is new is the controlled setting, in which $\E\Wtwo^2$ decays at every rate below the designed closed-loop spectral gap.

\noindent\emph{Organization.}
Sec.~\ref{sec:problem} states the model and the problem, Sec.~\ref{sec:design} recalls our mean-field approach and applies it to the agents, and Sec.~\ref{sec:main} states the main results. 
Sec.~\ref{sec:application} applies them, Sec.~\ref{sec:proof} proves them, Sec.~\ref{sec:conclusion} concludes, and Appendix~\ref{app:proofs} proves the auxiliary results.

\noindent\emph{Notation.} 
$\T^d \coloneqq (\R/\mathbb{Z})^d$, with $d \ge 1$, is the flat torus with periodic boundary conditions.
On $\T^d$, $C^k$, $L^p$, $W^{k,p}$ and $H^k \coloneqq W^{k,2}$ are the usual function spaces, and $L^2_\mu$ is the $L^2$ space with respect to a measure $\mu$.
$\Pcal(\T^d)$ denotes the probability measures on $\T^d$, with Wasserstein distances $\Wone$ and $\Wtwo$, and $(W * \mu)(x) \coloneqq \int W(x-y)\,d\mu(y)$ for $\mu \in \Pcal(\T^d)$.
For $\mu \in \Pcal(\T^d)$ with density bounded above and below by positive constants, $\potential$ is the space of functions $\varphi$, modulo constants, with $|\nabla \varphi| \in L^2_\mu$, equipped with the inner product $\langle \varphi, \psi \rangle_{\potential} \coloneqq \int \nabla\varphi \cdot \nabla\psi \, d\mu$.
For $\mathbf{x} = (x_1, \dots, x_N) \in (\T^d)^N$, $\mu^N_{\mathbf{x}} \coloneqq N^{-1}\sum_{i=1}^N \delta_{x_i}$ is its empirical measure, where $\delta_x$ is the Dirac measure at $x$, and $\Law(X)$ is the law of a random variable $X$.

\section{Model and problem statement}
\label{sec:problem}

A system of $N$ interacting agents evolves on $\T^d$ as
\begin{equation}
    \label{eq:mv-particles}
    dX_t^i = (b(X_t^i,\mu_t^N) + u_t^i) \, dt + \sqrt{2\sigma} \,dB_t^i,
\end{equation}
for $i = 1, \dots, N$, where $\mathbf{X}_t \coloneqq (X^1_t, \dots, X^N_t)$, $\mu^N_t \coloneqq \mu^N_{\mathbf{X}_t}$, $u^i_t \in \R^d$ is the input of agent $i$, $B^1, \ldots, B^N$ are independent Brownian motions, $\sigma > 0$ is the noise level, and $b(x,\mu) \coloneqq -\nabla V(x) - (\nabla W * \mu)(x)$, in which the confinement potential $V$ models an external field acting on each agent and the interaction potential $W$ the attraction and repulsion between pairs of agents.
Our standing assumptions are that $V, W \in C^2(\T^d)$ and $W$ is even.
Under these assumptions, without control and for independent initial positions with common law $\mu_0$, the empirical measure $\mu^N_t$ converges on every finite time interval to the solution $\mu_t$ of the McKean--Vlasov equation~\cite{Sznitman1991}
\begin{equation}
    \label{eq:mv-pde}
    \partial_t\mu_t = \nabla \cdot \left(\mu_t(\nabla V + \nabla W * \mu_t)\right) + \sigma \Delta\mu_t
\end{equation}
with initial distribution $\mu_0$.
Since $W$ is even, \eqref{eq:mv-pde} is the Wasserstein gradient flow~\cite{JordanKinderlehrerOtto1998,CarrilloMcCannVillani2003} of the free energy
\begin{equation*}
    \F(\mu) = \int V\,d\mu + \frac12\int W*\mu\,d\mu + \sigma\Ent(\mu),
\end{equation*}
where $\Ent(\mu) = \int \mu \log\mu \, dx$ if $\mu \ll  dx$ and $\Ent(\mu) = +\infty$ otherwise.
The equilibria of~\eqref{eq:mv-pde} are therefore the critical points $\bar\mu$ of $\F$, which satisfy
\begin{equation}
    \label{eq:stationary-density}
    \bar\mu = Z^{-1}e^{-\Phi/\sigma} \in C^2(\T^d), \qquad Z \coloneqq \int_{\T^d} e^{-\Phi/\sigma} \, dx,
\end{equation}
where $\Phi \coloneqq V + W * \bar\mu \in C^2(\T^d)$, so that $\bar\mu$ is bounded below by a positive constant.
The control target is a fixed critical point $\bar\mu$, which we aim to stabilize at rate $\delta > 0$.
A positive target density $p_* \in C^2(\T^d)$ prescribed by the task, as in~\cite{ZhengHanLin2022,Maffettone2025TAC}, becomes a critical point if the static potential $-\sigma\log p_* - W * p_* - V$ is added to $V$, since then $\bar\mu = p_*$ satisfies~\eqref{eq:stationary-density} with $\Phi = -\sigma\log p_*$.

The design of Sec.~\ref{sec:design} is based on the linearization of~\eqref{eq:mv-pde} at $\bar\mu$, and we recall it from~\cite{KMP_convex}.
Let $\mathcal{X} \coloneqq \potential[\bar\mu]$ and $\mathcal{X}'$ its dual.
The Riesz map $\rieszmap[\bar\mu] \colon \mathcal{X} \to \mathcal{X}'$, given by $\langle\rieszmap[\bar\mu]\varphi, \psi\rangle_{\mathcal{X}',\mathcal{X}} \coloneqq \langle\varphi,\psi\rangle_{\mathcal{X}}$, is an isometric isomorphism acting as $\rieszmap[\bar\mu]\varphi = -\nabla\cdot(\bar\mu\nabla\varphi)$~\cite[Sec.~2]{KMP_convex}.
Its inverse assigns to each $\mu$ with $\mu - \bar\mu \in \mathcal{X}'$ the function $\xi \coloneqq \rieszmap[\bar\mu]^{-1}(\mu-\bar\mu) \in \mathcal{X}$.
For $\varphi, \psi \in H^2(\T^d)$, the Wasserstein Hessian satisfies $\mathrm{Hess}_{\Wtwo} \F(\bar\mu)(\nabla\varphi, \nabla\psi) = a(\varphi,\psi)$, where
\begin{align*}
    a(\varphi,\psi) &\coloneqq \int \nabla^2 V \nabla\varphi \cdot \nabla\psi \, d\bar\mu + \sigma\int \nabla^2\varphi : \nabla^2\psi \, d\bar\mu \notag \\
    &\quad + \frac12\iint\nabla^2W(x-y) \bigl(\nabla\varphi(x)-\nabla\varphi(y)\bigr) \notag\\
    &\qquad\qquad\cdot\bigl(\nabla\psi(x)-\nabla\psi(y)\bigr) \, d\bar\mu(x) \, d\bar\mu(y).
\end{align*}
By~\cite[Thms.~3.3 and~3.4]{KMP_convex}, the self-adjoint operator $A$ on $\mathcal{X}$ associated with $a$ has compact resolvent. 
Let $\{(\lambda_k, e_k)\}_{k \in \mathbb{N}}$ be the eigenpairs satisfying
\begin{equation}\label{eq:A-eigenpairs}
    A e_k = \lambda_k e_k, \quad \langle e_k, e_\ell \rangle_{\mathcal{X}} = \delta_{k\ell}, \quad \lambda_1 \le \lambda_2 \le \cdots \to +\infty,
\end{equation}
normalized by $\int e_k \, d\bar\mu = 0$. 
By~\cite[Sec.~5.1]{KMP_convex}, $e_k \in W^{3,p}(\T^d)$ for all $p < \infty$, hence $e_k \in C^2(\T^d)$ by Morrey's embedding.
The linearization of~\eqref{eq:mv-pde} at $\bar\mu$ in $\mathcal{X}$ is $\partial_t\xi = -A \xi$~\cite[Prop.~3.6]{KMP_convex}.
Hence $\lambda_k$ is the rate of the linearized dynamics along $e_k$, and $\bar\mu$ is linearly unstable when some $\lambda_k < 0$, as for the targets of Sec.~\ref{sec:application}.
By definition of $\rieszmap[\bar\mu]$,
\begin{equation}\label{eq:duality}
    \langle \xi, e_k \rangle_{\mathcal{X}} = \langle \mu - \bar\mu,e_k \rangle_{\mathcal{X}', \mathcal{X}} = \int e_k \, d(\mu-\bar\mu).
\end{equation}
With $\bar\mu$ fixed, we ask whether a feedback designed on the mean-field model~\eqref{eq:mv-pde} to stabilize $\bar\mu$ keeps its decay rate when it is applied to the $N$ agents of~\eqref{eq:mv-particles} through their empirical measure, up to an error that vanishes as $N \to \infty$ and over a horizon that grows with $N$.
Thm.~\ref{thm:main} answers it positively for the feedback control of Sec.~\ref{sec:design}.

\section{Mean-field feedback control implementation}
\label{sec:design}

In~\cite{KMP_SICON,KMP_convex}, we designed a feedback control for the mean-field equation~\eqref{eq:mv-pde} that locally stabilizes $\bar\mu$ at a prescribed rate $\delta > 0$.
We recall it here and then apply it in~\eqref{eq:mv-particles}.
Define $\Sigma_\delta \coloneqq \{k : \lambda_k \le \delta\}$, which is finite, and $m\coloneqq|\Sigma_\delta|$.
Given actuators $\alpha_j \in C^2(\T^d)$, $j \in \Sigma_\delta$, the control operator $Bv \coloneqq \sum_{j \in \Sigma_\delta} v_j \alpha_j$ gives the controlled dynamics
\begin{equation}
    \label{eq:controlled-PDE}
    \partial_t\mu = \nabla \cdot \left(\mu \nabla\left(\frac{\delta\F}{\delta\mu}(\mu) + Bv(t)\right)\right),
\end{equation}
with time-dependent controls $v(t) = (v_j(t))_{j \in \Sigma_\delta} \in \R^m$.
Choosing $\alpha_j = e_j$ makes~\eqref{eq:controlled-PDE} locally exponentially stabilizable at $\bar\mu$ with rate $\delta$~\cite[Prop.~4.1 and Thm.~4.12]{KMP_convex}, so we make this choice from now on.
This stabilization is achieved by solving an exponentially weighted LQR problem for the linearization of~\eqref{eq:controlled-PDE} at $\bar\mu$, with bounded state weights $q_k \ge 0$ for each eigenfunction $e_k$ and $q_k > 0$ for $k \in \Sigma_\delta$, whose Riccati operator $\Pi$ satisfies $\Pi e_k = \pi_k e_k$~\cite[Prop.~4.4]{KMP_convex}, with
\begin{equation}\label{eq:pi-modewise}
    \pi_k = -(\lambda_k - \delta) + \sqrt{(\lambda_k - \delta)^2 + q_k}, \qquad k\in\Sigma_\delta.
\end{equation}
By~\eqref{eq:duality}, the LQR optimal control is $v_j = \pi_j z_j(\mu)$, with $z_j(\mu) \coloneqq \int e_j \, d(\mu-\bar\mu)$~\cite[Prop.~4.3]{KMP_convex}.
In closed loop, the linearized equation has spectral gap~\cite[Cor.~4.5]{KMP_convex} $\lambda_\Pi > \delta$.
Indeed, the feedback moves the rate along each eigenfunction $e_j$, $j \in \Sigma_\delta$, from $\lambda_j \le \delta$ to $r_j \coloneqq \lambda_j + \pi_j = \delta + \sqrt{(\lambda_j-\delta)^2 + q_j}$, and leaves the rates $r_k \coloneqq \lambda_k > \delta$ along the other eigenfunctions unchanged, so that $\lambda_\Pi = \min_k r_k$.
The expression for $z_j$ is defined for every $\mu \in \Pcal(\T^d)$ because $e_j$ is continuous.
We write $v(\mu) \coloneqq (\pi_j z_j(\mu))_{j \in \Sigma_\delta}$ for it and
\begin{equation}
    \label{eq:G}
    G[\mu] \coloneqq \nabla B v(\mu) = \sum_{j \in \Sigma_\delta} \pi_j \, z_j(\mu) \, \nabla e_j.
\end{equation}
We apply the same feedback control to the agents through its drift $-\nabla Bv$, evaluated on their empirical measure, namely
\begin{equation}
    \label{eq:implemented-feedback}
    u_t^i = -G[\mu_t^N](X_t^i),
\end{equation}
where $z_j(\mu^N_t) = N^{-1} \sum_k e_j(X^k_t)$ are the empirical moments, since $\int e_j \, d\bar\mu = 0$.
Since $|z_j(\mu)| \le \|e_j\|_{L^\infty}$ for every $\mu \in \Pcal(\T^d)$, \eqref{eq:G} gives $|u^i_t| \le \sum_j \pi_j \|e_j\|_{L^\infty} \|\nabla e_j\|_{L^\infty}$ for all $t$, $i$ and $N$.
Fig.~\ref{fig:diagram} summarizes the resulting algorithm, in which $z_j(\mu^N_t)$ are computed online and broadcast, and each agent evaluates~\eqref{eq:implemented-feedback} at its own position.
The closed-loop McKean--Vlasov SDE is
\begin{equation}
    \label{eq:closed-loop-MV-SDE}
    dX_t = (b(X_t,\mu_t) - G[\mu_t](X_t)) \, dt + \sqrt{2\sigma} \, dB_t,
\end{equation}
where $\mu_t = \Law(X_t)$.
For $\mu_0 \in \Pcal(\T^d)$, let $S_t^\Pi \mu_0 \coloneqq \Law(X_t)$, where $X$ solves~\eqref{eq:closed-loop-MV-SDE} with $\Law(X_0) = \mu_0$, which is well defined since~\eqref{eq:closed-loop-MV-SDE} is well posed by Lem.~\ref{lem:feedback-extension} and~\cite[Thm.~1.1]{Sznitman1991}.
The feedback control ensures the following local decay of the mean-field closed loop~\eqref{eq:closed-loop-MV-SDE}, which is the property that Thm.~\ref{thm:main} transfers to the agents.
\begin{prop}
    \label{prop:local}
    For every $0 <\gamma_1 <\lambda_\Pi$, there are $\varepsilon_{\gamma_1}, C_{\gamma_1} > 0$ such that every probability density $\mu$ with $\|\mu - \bar\mu\|_{L^2} \le \varepsilon_{\gamma_1}$ satisfies, for all $t \ge 0$,
    \begin{equation}
        \label{eq:local-stabilization-arbitrary-rate}
        \Wtwo(S_t^\Pi\mu, \bar\mu) \le C_{\gamma_1} e^{-\gamma_1 t} \|\mu - \bar\mu\|_{L^2}.
    \end{equation}
\end{prop}
This is~\cite[Thm.~4.12 and Cor.~4.13]{KMP_convex}, whose hypotheses hold here by~\cite[Sec.~5.1]{KMP_convex}.
An alternative proof, which also covers the properties of $(\lambda_k, e_k)$ used above, is given in Appendix~\ref{app:proofs}.
The solution $\hat\mu_t$ constructed there satisfies $\hat\mu_t = S_t^\Pi \mu$.
Indeed, the Fokker--Planck equation with the drift of~\eqref{eq:closed-loop-MV-SDE} frozen along $\hat\mu_t$ has a unique probability solution from $\mu$, by the duality argument in the proof of Prop.~\ref{prop:smoothing} applied to the difference of two solutions, so $\hat\mu_t$ is the law of the solution of the SDE with this frozen drift, which therefore solves~\eqref{eq:closed-loop-MV-SDE}.

\section{Main results}
\label{sec:main}

Throughout this section, the agents follow~\eqref{eq:mv-particles} with input~\eqref{eq:implemented-feedback} and start at a deterministic $\mathbf{x} \in (\T^d)^N$.
For Thms.~\ref{thm:main} and~\ref{thm:robust}, we assume that $\Sigma_\delta$ is finite, that $e_j \in C^2(\T^d)$ for $j \in \Sigma_\delta$, and that the mean-field closed loop satisfies~\eqref{eq:local-stabilization-arbitrary-rate} for every $0 < \gamma_1 < \lambda_\Pi$. 
For the feedback designed in Sec.~\ref{sec:design}, the first two conditions follow from the discussion in Sec.~\ref{sec:problem} and the third from Prop.~\ref{prop:local}.
The next theorem shows that the agents inherit these rates up to a sampling error of order $\beta_d(N)$, where $\beta_d(N) \coloneqq N^{-1/2}$ if $d < 4$, $N^{-1/2} \log(1+N)$ if $d = 4$ and $N^{-2/d}$ if $d > 4$.

\begin{thm}
    \label{thm:main}
    For every $0 < \gamma < \lambda_\Pi$, there exist $R, c, C > 0$ and $N_0 \in \mathbb{N}$ such that if $N \ge N_0$ and $\Wtwo(\mu_0^N, \bar\mu) < R$, then, for every $0 \le t \le e^{cN}$,
    \begin{equation}
        \label{eq:exponential-confinement-bound}
        \E\Wtwo^2(\mu_t^N,\bar\mu) \le C e^{-2\gamma t}\Wtwo^2(\mu_0^N,\bar\mu) + C\beta_d(N).
    \end{equation}
    The constants do not depend on $N$, $t$ or $\mathbf{x}$.
\end{thm}

The right-hand side of~\eqref{eq:exponential-confinement-bound} has two terms.
The first term is the transient, which decays at the rate $\gamma$, chosen as close to $\lambda_\Pi$ as desired, following the decay at the mean-field level in~\eqref{eq:local-stabilization-arbitrary-rate}.
The second term accounts for the sampling error, which is unavoidable even for $N$ independent samples of $\bar\mu$.
In this case, $\beta_d(N)$ bounds, up to a constant, the expected squared Wasserstein distance between the empirical measure and $\bar\mu$~\cite[Thm.~1]{FournierGuillin2015}.
The horizon $e^{cN}$ comes from the estimate~\eqref{eq:grid-exit-probability}, which bounds by $Ke^{-2cN}$ the probability that the empirical measure lies outside the ball of radius $R$ around $\bar\mu$ at one or more of the times $T,2T,\ldots,KT$.
In particular, $\E\Wtwo^2(\mu^N_t, \bar\mu) \le 2C\beta_d(N)$ for $(2\gamma)^{-1}\log(R^2/\beta_d(N)) \le t \le e^{cN}$, so the mean-square error falls below this bound after a time of order $\gamma^{-1} \log N$ and stays below it for a time exponential in $N$.
In general, we cannot extend this guarantee to all times, since local stabilization does not imply that $\bar\mu$ is a global minimizer of $\F + \frac{1}{2}\sum_j \pi_j z_j^2$, the free energy of the closed-loop mean-field equation~\cite[Prop.~4.6]{KMP_convex}.
Indeed, in closed loop, agent $i$ has drift $-\nabla_{x_i} H_N(\mathbf{X}_t)$, with $H_N(\mathbf{x}) \coloneqq \sum_i V(x_i) + \frac{1}{2N} \sum_{i,k} W(x_i - x_k) + \frac{N}{2} \sum_j \pi_j z_j(\mu^N_{\mathbf{x}})^2$, so for fixed $N$ the law of the agents converges as $t \to \infty$ to the invariant law proportional to $e^{-H_N/\sigma}$, which concentrates near the global minimizers of this free energy as $N \to \infty$ (by Sanov's theorem and Varadhan's lemma).
For the same reason, the result is local.

\begin{rem}
    \label{rem:scope}
    The proof of Thm.~\ref{thm:main} uses only the estimate~\eqref{eq:local-stabilization-arbitrary-rate}, the bounds of Lem.~\ref{lem:feedback-extension}, and that the drift is affine in $\mu$.
    These bounds also hold for every feedback control that is linear in finitely many moments, $v_j(t) = \int h_j\,d(\mu_t-\bar\mu)$ with $h_j \in C^1(\T^d)$, applied through $B$ with $\alpha_j \in C^2(\T^d)$.
    Thm.~\ref{thm:main} therefore applies to any such feedback that satisfies~\eqref{eq:local-stabilization-arbitrary-rate}, with $\lambda_\Pi$ replaced by the supremum of the rates $\gamma_1$ allowed there, and~\eqref{eq:G} is the case $\alpha_j = e_j$, $h_j = \pi_j e_j$.
\end{rem}

In practice, this implementation is not exact.
The offline quantities $e_j$ and $\pi_j$ are computed numerically, the moments are estimated from partial or noisy observations and transmitted with errors, the agents are not identical, and the model is not exact.
Each of these errors changes the drift of agent $i$ by some $r^i_t$, so that
\begin{equation}
    \label{eq:perturbed-loop}
    dX^i_t = (b(X^i_t,\mu^N_t) - G[\mu^N_t](X^i_t) + r^i_t) dt + \sqrt{2\sigma} dB^i_t.
\end{equation}
We call $(r^i)$ a perturbation of size $\bar{r}$ if it is progressively measurable with respect to the filtration $(\mathscr{F}_t)$ for which $(B^i)$ is a Brownian motion, and if, a.s., $|r^i_t| \le \bar{r}$ for all $t \ge 0$ and $i$.
We then obtain the following result.

\begin{thm}
    \label{thm:robust}
    For every $0 < \gamma < \lambda_\Pi$, with $R$ and $c$ as in Thm.~\ref{thm:main}, there exist $C, c_r > 0$ and $N_0 \in \mathbb{N}$, independent of $N$, $t$, $\mathbf{x}$ and $(r^i)$, such that if $N \ge N_0$, $\bar{r} \le c_r$ and $\Wtwo(\mu^N_0, \bar\mu) < R$, then every solution of~\eqref{eq:perturbed-loop} with a perturbation of size $\bar{r}$ satisfies, for every $0 \le t \le e^{cN}$,
    \begin{equation}
        \label{eq:robust-bound}
        \E\Wtwo^2(\mu_t^N,\bar\mu) \le Ce^{-2\gamma t} \Wtwo^2(\mu_0^N, \bar\mu) + C\beta_d(N) + C\bar{r}^2.
    \end{equation}
\end{thm}

Thm.~\ref{thm:robust} is an input-to-state estimate with respect to the errors $(r^i)$.
For $\bar{r} > c_r$, estimate~\eqref{eq:robust-bound} still holds after increasing $C$ if necessary, since $\Wtwo^2 \le d/4 \le C \bar{r}^2$ for $C \ge d/(4c_r^2)$. 
In this range, it gives no information though.
Its term $C\bar{r}^2$ does not decrease with $N$, since a perturbation such as an error in the broadcast moments acts on all agents alike and is not averaged out by sampling.
For instance, errors $|\varepsilon_j(t)| \le \bar\varepsilon$ in the broadcast moments give $r^i_t = -\sum_j \pi_j \varepsilon_j(t) \nabla e_j(X^i_t)$ and $\bar{r} = \bar\varepsilon\sum_j \pi_j\|\nabla e_j\|_{L^\infty}$, computed $\tilde e_j$ and $\tilde\pi_j$ give $\bar{r} \le C\max_j(\|\tilde e_j - e_j\|_{C^1} + |\tilde\pi_j - \pi_j|)$, and true potentials $V', W'$ give $\bar{r} \le \|\nabla(V'-V)\|_{L^\infty} + \|\nabla(W'-W)\|_{L^\infty}$.

\section[Applications]{Applications}
\label{sec:application}

We apply this developed control strategy to two settings in which a central unit observes a large population and broadcasts the moments $z_j(\mu_t^N)$ to all agents.
In Sec.~\ref{sec:opinion}, a central planner keeps the opinions of individuals from splitting into clusters, in Sec.~\ref{sec:openloop}, we compare this feedback with an open-loop optimal control, and in Sec.~\ref{sec:ring}, the control keeps a swarm in a ring formation that would otherwise break.

\subsection[Preventing opinion fragmentation]{Preventing opinion clusters}
\label{sec:opinion}

\begin{figure*}[t]
    \centering
    \includegraphics[width=\textwidth]{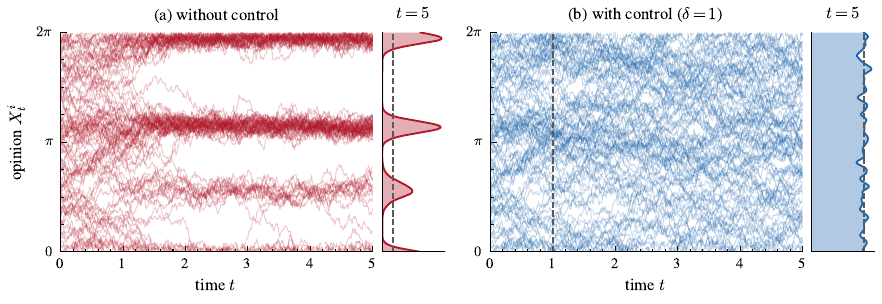}\\[1mm]
    \includegraphics[width=\textwidth]{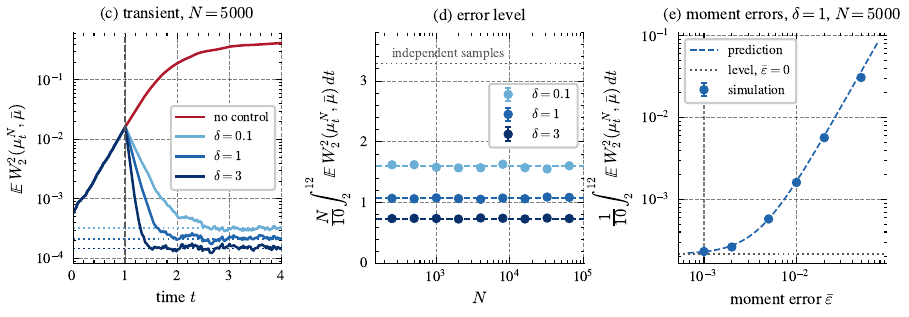}
    \caption{{\bf Opinion dynamics}.
    Panels (a)--(c) start from the same $N = 5000$ uniformly sampled opinions, and the control is switched on at $t=1$ (black dashed line).
    (a,b) Opinions of $100$ agents without and with the feedback control ($\delta = 1$), and the final densities, with the target density $\bar\mu = 1/2\pi$ dashed.
    (c) $\E\Wtwo^2(\mu^N_t,\bar\mu)$ computed over $10$ realizations of the Brownian motions, each used for all four curves, with the predicted levels (dotted).
    (d) $\frac{N}{10}\int_2^{12}\E\Wtwo^2(\mu^N_t, \bar\mu)\,dt$, mean and standard error over $30$ runs, with the prediction $\sigma \sum_k 1/r_k$ (dashed) and the value $\pi^2/3$ for $N$ independent samples of $\bar\mu$ (dotted).
    (e) The same time average without the factor $N$, for $\delta = 1$ and $N = 5000$, when every broadcast moment carries the constant error $\bar\varepsilon$, mean and standard error over $20$ runs, with the linearized prediction (dashed) and the level for $\bar\varepsilon = 0$ (dotted).
    All the runs use the Euler--Maruyama scheme with time step $0.002$.}
    \label{fig:opinion}
\end{figure*}

In bounded-confidence models for opinion dynamics, each agent is attracted only by the opinions close to its own~\cite{HegselmannKrause2002}.
We consider opinions on the circle $\R/2\pi\mathbb{Z}$ with a smooth version of this model with $V = 0$ and
\[
W(x) = -2\sum_{n \ge 1} e^{-\ell^2n^2/2} \cos(nx),
\]
which is, up to a constant, proportional to the wrapped Gaussian density with standard deviation $\ell$.
Each agent is thus attracted by the opinions within a distance of about $\ell$ of its own.
At the uniform density $\bar\mu = 1/2\pi$, the eigenfunctions of the Hessian $A$ are $\sqrt{2}\cos(nx)/n$ and $\sqrt{2}\sin(nx)/n$, with eigenvalue $\lambda_n = n^2(\sigma-e^{-\ell^2n^2/2})$, so the uniform state is unstable when $\sigma < e^{-\ell^2/2}$, and the agents then form opinion clusters~\cite{GarnierPapanicolaouYang2017,CarrilloGvalaniPavliotisSchlichting2020}.
The control then models a central planner that keeps the opinions of individuals evenly spread.
We take $\ell = \sqrt{\log{2}}/2$ and $\sigma = 0.225$, for which the frequencies $n = 1, \dots, 4$ are unstable, with $\lambda_n \approx -0.69$, $-1.93$, $-2.10$ and $-0.40$, while $\lambda_5 \approx 2.76$.
We set $q_k = 1$ and compare the feedback control for $\delta = 0.1$,  $\delta = 1$, and $\delta = 3$.
The first two use $m = 8$ actuators and the third uses $m = 10$, so that $\lambda_\Pi \approx 1.22$, $2.72$ and $4.03$, respectively.

Fig.~\ref{fig:opinion}(a,b) shows the effect of the mean-field controller on the agents' opinions.
In the uncontrolled dynamics, the agents split into clusters within two time units, whereas when controlled, switched on at $t = 1$, they stay uniformly distributed over the circle.
Fig.~\ref{fig:opinion}(c) tests the transient of Thm.~\ref{thm:main} from the same initial opinions.
Until $t = 1$, $\E\Wtwo^2$ grows with the instability, and once the control is switched on it decays like $e^{-2\gamma t}$ with rate $\gamma \approx 2.2$, $3.9$ and $8.1$ (above the computed $\lambda_\Pi$), until it reaches a constant level.
Fig.~\ref{fig:opinion}(d) shows that, after the transient, $\E\Wtwo^2$ is proportional to $N^{-1}$, below the bound $\beta_1(N) = N^{-1/2}$ from~\cite{FournierGuillin2015}.
This level, shown by the dotted lines in~(c) and the dashed lines in~(d), is predicted by the linearized closed-loop dynamics.
By Itô's formula, the moments $z_k(\mu^N_t) = N^{-1}\sum_i e_k(X^i_t)$ evolve approximately as the Ornstein--Uhlenbeck processes $dz_k = -r_k z_k\,dt + (2\sigma/N)^{1/2}\,d\widetilde{B}_k$, with closed-loop rates $r_k$ of Sec.~\ref{sec:design} and independent Brownian motions $\widetilde{B}_k$, since the $e_k$ are orthonormal in $\mathcal{X}$.
Each moment thus has stationary variance $\sigma/(N r_k)$, and since $\Wtwo^2(\mu^N_t, \bar\mu) \approx \sum_k z_k(\mu^N_t)^2$ near $\bar\mu$, this level is approximately $N^{-1} \sum_k \sigma/r_k$.
This gives $1.61/N$, $1.08/N$ and $0.74/N$ for the three choices of $\delta$, respectively.
The predictions match the simulations for every $N$, and lie below $\pi^2 / (3N)$ for $N$ independent samples of $\bar\mu$.

Fig.~\ref{fig:opinion}(e) tests Thm.~\ref{thm:robust} for $\delta = 1$ and $N = 5000$ when every empirical moment carries the constant error $\varepsilon_j(t) = \bar\varepsilon$, so that the agents receive $z_j(\mu^N_t) + \bar\varepsilon$ instead of $z_j(\mu^N_t)$.
Then $\bar{r} = \bar\varepsilon\sum_j \pi_j \|\nabla e_j\|_{L^\infty}$, so the term $C\bar{r}^2$ in~\eqref{eq:robust-bound} is of order $\bar\varepsilon^2$.
In the linearized dynamics, each controlled moment settles at $z_j = -\pi_j\bar\varepsilon/r_j$, and adding the squares of these shifts to the predicted level $N^{-1}\sum_k \sigma/r_k$ gives the dashed line in~(e).
The measured error stays at the level for $\bar\varepsilon = 0$ while $\bar\varepsilon$ is below the size $\sqrt{\sigma/(N r_j)} \approx 0.004$ of the fluctuations of the moments, then grows like $\bar\varepsilon^2$, and agrees with this prediction.
An external force $\bar{d}\sin X^i_t$ on every agent, for which $\bar{r} = \bar{d}$, gives the same agreement with the predicted growth $\bar{d}^2/(2r_1^2)$, which we do not depict.

\subsection{Comparison with open-loop optimal control}
\label{sec:openloop}

\begin{figure*}[t]
    \centering
    \includegraphics[width=\textwidth]{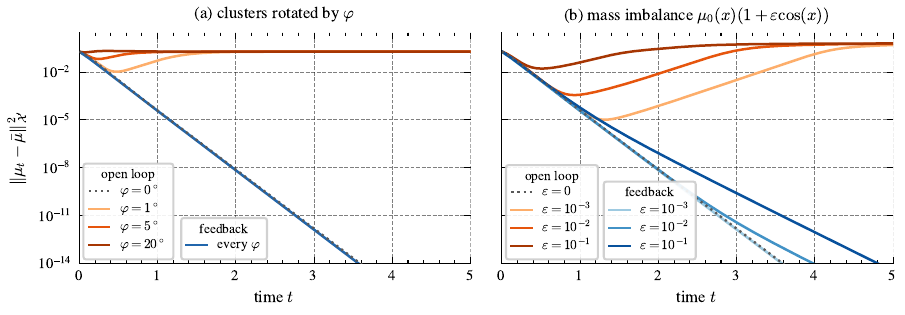}
    \caption{{\bf Feedback versus open-loop optimal control} for the mean-field model of Sec.~\ref{sec:opinion} with $\delta = 1$.
    The open-loop control $v^{\rm ol}$ is optimal for the three-cluster state $\mu_0$ and is applied without change to (a) $\mu_0(x + \varphi)$ for $\varphi$ fixed and (b) $\mu_0(x)(1 + \varepsilon \cos(x))$.
    Orange curves use $v^{\rm ol}$ and blue curves the feedback, with darker shades for larger perturbations, and the dotted curve is $v^{\rm ol}$ applied to $\mu_0$ itself.
    In (a), the feedback gives the same curve for every $\varphi$.}
    \label{fig:openloop}
\end{figure*}

An open-loop optimal control is computed for a fixed initial distribution.
To illustrate how sensitive the stabilization can be to small perturbations of this distribution, we compare open-loop and feedback control on the model of Sec.~\ref{sec:opinion}, as~\cite{AlbiChoiFornasierKalise2017} does for other mean-field models, with both controls derived from the cost $J(v)$ defined as
\begin{equation*}
    \begin{aligned}
    \frac{1}{2} \int_0^T e^{2\delta t}(\|\mu_t-\bar\mu\|^2_{\mathcal{X}'} + |v(t)|^2)\,dt + \frac{e^{2\delta T}}{2}\langle\Pi\xi_T,\xi_T\rangle_{\mathcal{X}},
    \end{aligned}
\end{equation*}
where $\mu_t$ solves~\eqref{eq:controlled-PDE} and $\xi_T \coloneqq \rieszmap[\bar\mu]^{-1}(\mu_T-\bar\mu)$.
Since $(e_k)$ is an orthonormal basis of $\mathcal{X}$, \eqref{eq:duality} gives $\|\mu - \bar\mu\|^2_{\mathcal{X}'} = \sum_k z_k(\mu)^2$, so $J$ has the same running cost as the LQR problem of Sec.~\ref{sec:design} with $q_k = 1$, and its terminal term is the value function of that problem from $T$ to infinity.

We take $\delta = 1$, $T = 5$ and, as $\mu_0$, the stationary state of the uncontrolled equation with three equal clusters, which is a saddle point of $\F$.
We compute the minimizer $v^{\rm ol}$ of $J$ for this $\mu_0$ by the reduced-gradient method with Barzilai--Borwein steps of~\cite{KMPV_LCSS,BicegoKalisePavliotis2024} and the non-monotone line search of~\cite{Raydan1997}.
The equation~\eqref{eq:controlled-PDE} is discretized by its Fourier moments of frequencies $n \le 48$ and the fourth-order Runge--Kutta scheme with time step $0.002$, and the gradient of the discretized cost is computed by automatic differentiation.
Since $\bar\mu$ is unstable, this gradient is badly conditioned in $v$, so we optimize over $w$ with $v(t) = v(\mu_t) + e^{-\delta t}w(t)$, which for a fixed $\mu_0$ is a one-to-one change of variables and leaves the minimizer unchanged.

Fig.~\ref{fig:openloop} applies $v^{\rm ol}$ and the feedback control to two perturbations of $\mu_0$, a rotation of the clusters by an angle $\varphi$ and a mass imbalance $\mu_0(x)(1 + \varepsilon\cos(x))$.
Since $V = 0$ and $\bar\mu$ is uniform, the closed loop commutes with rotations, so the feedback gives the same decay for every $\varphi$, and the mass imbalance only slows this decay, which still goes below $10^{-14}$ by $t = 5$ for $\varepsilon = 0.1$.
The open-loop control, in contrast, brings the distance to $\bar\mu$ only down to $10^{-2}$ for a rotation by $1^\circ$, and to $10^{-5}$ for an imbalance $\varepsilon = 10^{-3}$, after which the clusters form again.
This comes from the instability of $\bar\mu$.
Since $v^{\rm ol}$ does not react to the deviation from the nominal trajectory, the unstable frequencies $n \le 4$ amplify this deviation at rates up to $|\lambda_3| \approx 2.1$, so a perturbation of size $\varepsilon$ reaches order one after a time that grows only like $\log(1/\varepsilon)$.
This sensitivity is the reason why~\cite[Sec.~4.2]{BicegoKalisePavliotis2024} stabilizes unstable states by a receding-horizon feedback instead of an open-loop control.

The same mechanism acts on agents, because the empirical measure of $N$ agents sampled from $\mu_0$ differs from $\mu_0$ by a perturbation of order $N^{-1/2}$. 
For the particles, we use the duality relation~\eqref{eq:duality} and integration by parts to compute $\|\mu_t^N - \bar\mu\|_{\mathcal{X}'}^2 = 2 \pi \int_0^{2\pi} (F - \bar{F})^2 \, dx$, where $F$ is the difference of the cumulative distributions and $\bar{F}$ its spatial mean.
For $N = 10^3$, $10^4$ and $10^5$, averaged over $20$ realizations, $v^{\rm ol}$ brings $\|\mu^N_t - \bar\mu\|^2_{\mathcal{X}'}$ down only to $1.9 \cdot 10^{-2}$, $4.1 \cdot 10^{-3}$ and $9.8 \cdot 10^{-4}$, and this distance is back above $0.1$ at $t \approx 1.1$, $1.7$ and $2.3$.
Increasing $N$ by a factor of ten thus adds about $0.6$ time units, of the order of $\log(10)/(2|\lambda_3|) \approx 0.55$, suggesting that the open-loop control keeps the agents near $\bar\mu$ for a time of order $\log N$.
The feedback control, in contrast, brings the agents from the clusters to an error of order $N^{-1}$ by $t = 2$, where $N\|\mu^N_t - \bar\mu\|^2_{\mathcal{X}'}$ averages $1.05$, $1.07$ and $1.06$ over $t \in [2, 5]$, close to the prediction $1.08$ of Sec.~\ref{sec:opinion}.

\subsection{Preventing the breakup of a ring formation}
\label{sec:ring}

Ring patterns are self-organized states that appear in first-order models of biological swarms, in which agents repel each other at short range and attract each other at long range~\cite{Bertozzi2015Rings,Balague2013}.
In these models $W(x) = w(|x|)$, and two agents at distance $s$ repel each other with the force $F(s) = -w'(s)$ when $F(s) > 0$ and attract each other when $F(s) < 0$.
For instance, the power law $F(s) = s^{p_1} - a s^{p_2}$ with $p_1 < p_2$ is repulsive at short range and attractive at long range.
For this force, the ring is a steady state of the mean-field model with $\sigma = 0$, but it is stable only in a region of the $(p_1,p_2)$ plane, above which mode $3$ becomes unstable~\cite[Sec.~4, Fig.~4.1(a)]{Bertozzi2015Rings}.
We take $p_1 = 1$, $p_2 = 5$ and $a = 1$, outside this region, that is $W(x) = |x|^6/6 - |x|^2/2$, and $V = 0$, so the target is a stationary state of the agents' own interactions, which break it into three clusters.
With the noise $\sigma = 0.003$, the ring has radius $0.56$ and radial standard deviation $0.044$, and the Hessian $A$ has the eigenvalues $\lambda_1 = \lambda_2 \approx -0.082$ for the eigenfunctions of angular frequency $3$, $\lambda_3 = \lambda_4 = 0$ for the translations and $\lambda_5 = \lambda_6 \approx 0.156$.
We work on the torus of side $4$, on which $W$ is made periodic and $C^2$ by a change only where a coordinate of $x$ exceeds $1.5$ in absolute value.
The interaction force therefore coincides with that in free space whenever the swarm spans less than $1.5$ in each coordinate. 
The largest span recorded in the simulations of Table~\ref{tab:ring} was $1.388$.
We compute $\bar\mu$ by a damped fixed-point iteration for~\eqref{eq:stationary-density} with reflection symmetry and the eigenfunctions of $A$ by a shift-invert Arnoldi method on a $256^2$ Fourier grid. 
We evaluate $\{e_j\}_j$ and $\{\nabla e_j\}_j$ using periodic cubic splines.

We ask whether a few moments suffice to keep the formation and how the resulting feedback compares with one that uses the whole density.
We set $q_k = 1$ and consider two values of $\delta$.
For $\delta = 0.1$, the control uses $m = 4$ actuators and gives $\lambda_\Pi \approx 0.156$, while for $\delta = 1$, it uses $m = 22$ actuators and gives $\lambda_\Pi \approx 1.16$.
As a baseline, we adapt the density feedback of~\cite{ZhengHanLin2022}, designed for non-interacting agents and labelled KDE in Table~\ref{tab:ring}. 
We add to the agents' own drift the control $u = -\alpha\nabla(\hat\rho - \bar\mu_h)/\hat\rho$, where $\hat\rho$ is a Gaussian kernel density estimate with bandwidth $h$ on a $256^2$ grid, and $\bar\mu_h$ is $\bar\mu$ smoothed by the same kernel, since $\hat\rho$ estimates $\mu^N_t$ smoothed by it.
We omit the term $\sigma \nabla \hat\rho/\hat\rho$ of the original field, which cancels the noise when the field is the whole drift of agents that do not interact, but makes $\bar\mu$ non-stationary.

We simulate $N = 300$ agents to $T = 100$ by Euler--Maruyama from common initial positions.
We use the same Brownian increments and time step $0.01$ for both our controllers and the uncontrolled agents.
KDE uses the time step $\min\{0.002, h^2/\alpha\}$, since for narrow kernels a larger step can artificially increase the control effort.
Since the unstable eigenfunctions have angular frequency $3$, we measure the tendency of the agents to form three clusters by $\chi_3 \coloneqq |N^{-1}\sum_i e^{3\mathrm{i}\theta_i}|$, where $\theta_i$ is the angle of agent $i$ about the centre of the swarm (about $0.05$ for $300$ independent uniform angles and about $0.8$ for three clusters). 
Two actuators stabilize the centre of the ring, whose displacement is captured by $\Wtwo$ but not by $\chi_3$.
We measure the control effort by the root-mean-square (RMS) input $(N^{-1} \sum_i |u^i_t|^2)^{1/2}$.
We tune the parameters $(\alpha, h)$ of KDE over $60$ pairs with $\alpha \in [0.01,5]$ and $h \in [0.05,0.5]$ using ten seeds.
For each $\delta$, we select the pair with the smallest mean $\chi_3$ among those that preserve the formation and whose mean RMS input does not exceed that of our approach.
Table~\ref{tab:ring} compares our feedback with the corresponding KDE controller for each $\delta$ using ten other seeds.

\begin{figure}[t]
    \centering
    \begin{tikzpicture}
    \node[inner sep=0] (ringplot) {\includegraphics[width=\columnwidth]{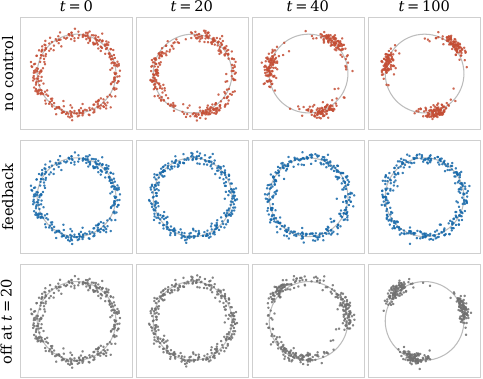}};
    \draw[line width=1.05pt] ([xshift=-.086\columnwidth,yshift=.016\columnwidth]ringplot.south east)
        -- ++(.07296\columnwidth,0) node[midway,above,inner sep=1.1pt,font=\scriptsize] {$0.5$};
    \end{tikzpicture}
    \caption{{\bf Unstable ring formation}.
    Top: without control.
    Middle: controlled at rate $\delta = 1$ with $m = 22$ actuators.
    Bottom: feedback control switched off at $t = 20$. 
    Scale bar, $0.5$ spatial units.}
    \label{fig:ring-snapshots}
\end{figure}

\begin{table}[t]
    \caption{{\bf Controllers for the unstable ring}.
    Averages of $\chi_3$, of $\Wtwo^2(\mu^N_t,\bar\mu)$ and of the RMS input over $t \in [50, 100]$ and $10$ seeds, for $N = 300$.
    For KDE, we give $(\alpha,h)$.}
    \label{tab:ring}
    \vspace{4pt}
    \centering
    \small
    \begin{tabular}{lccc}
        \hline
        Controller & $\chi_3$ & $10^3\,\Wtwo^2$ & RMS input \\
        \hline
        None & $0.81$ & $52.4$ & $0$ \\
        $\delta = 0.1$ & $0.0148$ & $1.52$ & $0.0066$ \\
        KDE, $(0.117, 0.35)$ & $0.0217$ & $1.41$ & $0.0064$ \\
        $\delta = 1$ & $0.0099$ & $1.09$ & $0.0184$ \\
        KDE, $(0.43, 0.30)$ & $0.0096$ & $1.16$ & $0.0182$ \\
        \hline
    \end{tabular}
\end{table}

Fig.~\ref{fig:ring-snapshots} shows that, without control, the ring breaks into three clusters between $t \approx 20$ and $t \approx 40$, whereas the feedback keeps it, and that the ring breaks again when the control is switched off at $t = 20$.
Table~\ref{tab:ring} shows that four moments are enough to keep the formation.
Indeed, with $\delta = 0.1$, the feedback only acts on the unstable eigenfunctions and on the translations, and the other modes are already stable without control.
The design $\delta = 1$ also acts on stable modes and keeps a tighter formation, with about three times the input.
As in Sec.~\ref{sec:opinion}, the linearized dynamics predict the corresponding decrease of $4.3 \cdot 10^{-4}$ in $\E\Wtwo^2$.

Our approach performs comparably to KDE at similar control effort, despite using only a few empirical moments.
For $\delta = 0.1$, KDE gives a $46\%$ larger $\chi_3$ but a $7\%$ smaller $\E\Wtwo^2$ than our feedback.
For $\delta = 1$, KDE gives a similar $\chi_3$ and a $7\%$ larger $\E\Wtwo^2$.
The choice between the two controllers therefore depends on the available information.
KDE does not require explicit knowledge of $W$, although we tune its parameters by simulating the model.
At each step, it broadcasts the updated velocity field.
Our feedback control, in contrast, requires the model to compute the eigenfunctions offline but broadcasts only $m$ moments, independently of $N$.
On the full grid used here, this computation requires $n^d$ nodes for $n$ points per axis, which becomes costly for $d \ge 3$ and motivates the use of alternative numerical methods.
Finally, we test our design strategy on small populations.
For each $N \in \{10, 20, 30, 50, 100\}$, we perform $20$ runs for each value of $\delta$ and without control.
Our approach preserves the ring up to $T = 400$ in every run, and the mean $\chi_3$ decreases like $N^{-1/2}$, whereas every uncontrolled run loses the formation.

\section{Proofs of Theorems~\ref{thm:main} and~\ref{thm:robust}}
\label{sec:proof}

The proof of Thm.~\ref{thm:main} follows the block strategy of~\cite[Sec.~4]{SeoEtAl2026}.
Time is cut into blocks of a fixed length $T$, and at the start of each block, the mean-field closed loop is restarted from the current empirical measure of the agents.
Over one block, the agents stay close to this restarted flow (Lems.~\ref{lem:conditional-consistency} and~\ref{lem:block-diff-concentration}).
Over the same block, the restarted flow contracts the distance to $\bar\mu$ by a factor $q < e^{-\gamma T}$ (Prop.~\ref{prop:local-block-contraction}).
Combining the two estimates gives a recursion for the distance to $\bar\mu$ at the block endpoints.
All these steps use the following bounds on the closed-loop drift, for which the proof is in the appendix, as are those of Lems.~\ref{lem:conditional-consistency} and~\ref{lem:block-diff-concentration} and of Prop.~\ref{prop:smoothing}.

\begin{lem}
    \label{lem:feedback-extension}
    Set $b_\delta(x,\mu) \coloneqq b(x,\mu) - G[\mu](x)$.
    There are constants $M_\star, L_\star < \infty$, depending only on $V$, $W$, and $\{(\pi_j, e_j)\}_{j \in \Sigma_\delta}$, such that
    \[
    \sup_{\mu \in \Pcal(\T^d)} \|b_\delta(\cdot,\mu)\|_{W^{1,\infty}(\T^d)} \le M_\star
    \]
    and, for all $\mu, \eta \in \Pcal(\T^d)$,
    \begin{equation}
        \label{eq:drift-W1-lipschitz}
        \|b_\delta(\cdot,\mu) - b_\delta(\cdot,\eta)\|_{L^\infty(\T^d)} \le L_\star \Wone(\mu,\eta).
    \end{equation}
    Consequently, \eqref{eq:closed-loop-MV-SDE} and the closed-loop particle system are well posed for every initial distribution, and with $\Lambda \coloneqq M_\star + L_\star$ and for $\mu, \eta \in \Pcal(\T^d)$ and $t \ge 0$,
    \begin{equation}
        \label{eq:finite-time-lipschitz}
        \Wtwo(S_t^\Pi\mu, S_t^\Pi\eta) \le e^{\Lambda t}\Wtwo(\mu, \eta).
    \end{equation}
\end{lem}

The first step compares the agents with the restarted flow over one block, uniformly in their initial positions.
For $\mathbf{x} \in (\T^d)^N$, write $\mu_t^{N, \mathbf{x}}$ for the empirical measure of the particle system with $X_0^{i,\mathbf{x}} = x_i$, so that $\mu_0^{N,\mathbf{x}} = \mu^N_{\mathbf{x}}$.

\begin{lem}
    \label{lem:conditional-consistency}
    For every $T > 0$ there is $C_T > 0$, independent of $N$ and $\mathbf{x}$, such that
    \begin{equation}
        \label{eq:conditional-consistency}
        \sup_{\mathbf{x} \in (\T^d)^N} \sup_{0 \le t \le T} \E\Wtwo^2\left(\mu_t^{N,\mathbf{x}}, S_t^\Pi \mu_{\mathbf{x}}^N\right) \le C_T\beta_d(N).
    \end{equation}
    Consequently, for every $s \ge 0$ and $0 \le t \le T$, a.s.,
    \begin{equation}\label{eq:conditional-consistency-restart}
        \E\left[\Wtwo^2\left(\mu_{s+t}^N, S_t^\Pi\mu_s^N\right)\,\middle|\,\mathscr{F}_s\right] \le C_T\beta_d(N).
    \end{equation}
\end{lem}

Define $Z_{k+1} \coloneqq \Wtwo(\mu_{(k+1)T}^N, S_T^\Pi\mu_{kT}^N)$, the distance at time $(k+1)T$ between the agents and the flow restarted at $kT$.
Lem.~\ref{lem:conditional-consistency} bounds its conditional mean, and the next lemma completes the first step by showing that larger values are exponentially unlikely in $N$.

\begin{lem}
    \label{lem:block-diff-concentration}
    For every fixed $T > 0$, every $\epsilon \ge 0$ and $k \ge 0$,
    \begin{equation}\label{eq:conditional-block-defect-concentration}
        \mathbb{P}\left(Z_{k+1} \ge \sqrt{C_T \beta_d(N)} + \epsilon\,\middle|\,\mathscr{F}_{kT}\right) \le e^{-c_T N \epsilon^2},
    \end{equation}
    a.s., where $C_T$ is the constant of Lem.~\ref{lem:conditional-consistency} and $c_T \coloneqq \bigl(4\sigma T(2 + e^{2\Lambda T})\bigr)^{-1}$.
\end{lem}

The second step is the contraction of the restarted flow, which comes from~\eqref{eq:local-stabilization-arbitrary-rate}.
This estimate applies only to densities close to $\bar\mu$ in $L^2$, whereas the flow starts from an empirical measure $\mu$.
After any $t > 0$, however, $S_t^\Pi \mu$ has a density, which is close to $\bar\mu$ in $L^2$ when $\mu$ is close to $\bar\mu$ in $\Wtwo$.

\begin{prop}
    \label{prop:smoothing}
    For every $\tau > 0$ there is $C_\tau > 0$, depending only on $\tau$, $d$, $\sigma$, $\|\bar\mu\|_{L^\infty}$, $M_\star$ and $L_\star$, such that for every $\mu \in \Pcal(\T^d)$ the measure $S_\tau^\Pi\mu$ has a density and
    \begin{equation*}
        \left\|S_\tau^\Pi\mu - \bar\mu\right\|_{L^2(\T^d)} \le C_\tau \Wtwo(\mu,\bar\mu).
    \end{equation*}
\end{prop}

\begin{prop}
    \label{prop:local-block-contraction}
    Fix $0 < \gamma < \lambda_\Pi$.
    Then there exist $T, R > 0$ and $q \in (0, e^{-\gamma T}]$ such that if $\Wtwo(\mu, \bar\mu) \le R$, then $\Wtwo(S_T^\Pi\mu,\bar\mu) \le q \Wtwo(\mu,\bar\mu)$.
\end{prop}

\begin{pf}
    Fix $\tau > 0$ and set $\gamma_1 \coloneqq (\gamma+\lambda_\Pi)/2$, let $\varepsilon_{\gamma_1}$ and $C_{\gamma_1}$ be given by~\eqref{eq:local-stabilization-arbitrary-rate}, and let $C_\tau$ be given by Prop.~\ref{prop:smoothing}.
    Choose $R > 0$ so that $C_\tau R \le \varepsilon_{\gamma_1}$.
    If $\Wtwo(\mu, \bar\mu) \le R$, Prop.~\ref{prop:smoothing} and~\eqref{eq:local-stabilization-arbitrary-rate} give, for $T > \tau$,
    \[
    \Wtwo(S_T^\Pi\mu,\bar\mu) \le C_{\gamma_1} C_\tau e^{-\gamma_1 (T-\tau)} \Wtwo(\mu, \bar\mu).
    \]
    Choose $T > \max\{\tau, (\log(C_{\gamma_1}C_\tau) + \gamma_1\tau)/(\gamma_1 - \gamma)\}$ and $q \coloneqq C_{\gamma_1}C_\tau e^{-\gamma_1(T-\tau)}$. Then $q < e^{-\gamma T} < 1$. \qed
\end{pf}

\begin{pf*}{Proof of Theorem~\ref{thm:main}.}
    Let $T$, $R$ and $q$ be given by Prop.~\ref{prop:local-block-contraction}.
    Set $D_k \coloneqq \Wtwo(\mu_{kT}^N,\bar\mu)$ and $\kappa \coloneqq \inf\{k \ge 0 : D_k \ge R\}$.
    If $k < \kappa$, triangle inequality and Prop.~\ref{prop:local-block-contraction} give
    \begin{equation}
        \label{eq:stopped-distance-recurrence}
        D_{k+1} \le Z_{k+1} + \Wtwo(S_T^{\Pi} \mu_{kT}^N, \bar\mu) \le Z_{k+1} + q D_k.
    \end{equation}
    Since $D_0 < R$, we have $\kappa \ge 1$.
    If $k < \kappa \le k + 1$, then $D_{k+1} \ge R > D_k$, so~\eqref{eq:stopped-distance-recurrence} gives $Z_{k+1} > (1-q)R$.
    Set $a_N \coloneqq \sqrt{C_T\beta_d(N)}$, $c \coloneqq c_T(1-q)^2R^2/8$, and choose $N_0$ so that $a_N \le (1-q)R/2$ and $e^{-cN} \le \beta_d(N)$ for $N \ge N_0$.
    Taking expectations in~\eqref{eq:conditional-block-defect-concentration} with $\epsilon = (1-q)R/2$ gives, for every integer $K \ge 1$,
    \begin{equation}
        \label{eq:grid-exit-probability}
        \mathbb{P}(\kappa \le K) \le \sum_{j=0}^{K-1} \mathbb{P}(Z_{j+1} > (1-q)R) \le K e^{-2cN}.
    \end{equation}
    Set $Y_k \coloneqq \bigl(\E[D_k^2\mathbf{1}_{\{k < \kappa\}}]\bigr)^{1/2}$.
    Since $\{k + 1 < \kappa\} \subseteq \{k < \kappa\}$, Minkowski's inequality, \eqref{eq:stopped-distance-recurrence} and~\eqref{eq:conditional-consistency-restart} give $Y_{k+1} \le qY_k + a_N$, and iterating from $Y_0 = D_0$ gives $Y_k \le q^k D_0 + a_N/(1-q)$.
    Finally, let $t = kT + s$ with $0 \le s < T$.
    On $\{k < \kappa\}$ we use~\eqref{eq:conditional-consistency-restart} and~\eqref{eq:finite-time-lipschitz} with $S_s^\Pi \bar\mu = \bar\mu$, and on $\{k \ge \kappa\}$ we use $\Wtwo^2 \le d/4$ and~\eqref{eq:grid-exit-probability}.
    For $t \le e^{cN}$, $ke^{-2cN} \le e^{-cN}/T \le \beta_d(N)/T$ and $q^k \le e^{\gamma T}e^{-\gamma t}$, so Minkowski's inequality and the bound on $Y_k$ give
    \[
    \begin{aligned}
    \bigl(\E\Wtwo^2(\mu_t^N,\bar\mu)\bigr)^{1/2}
    &\le a_N + e^{\Lambda T}Y_k + \tfrac12\sqrt{dke^{-2cN}}\\
    &\le e^{(\Lambda+\gamma)T-\gamma t}D_0 + J_T\sqrt{\beta_d(N)},
    \end{aligned}
    \]
    where $B_T \coloneqq 1 + e^{\Lambda T}/(1-q)$ and $J_T \coloneqq B_T\sqrt{C_T} + \sqrt{d/(4T)}$.
    Squaring this estimate proves~\eqref{eq:exponential-confinement-bound} with $C \coloneqq 2\max\{e^{2(\Lambda+\gamma)T}, J_T^2\}$.
    \qed
\end{pf*}

\begin{pf*}{Proof of Theorem~\ref{thm:robust}.}
    With the constants of the proof of Thm.~\ref{thm:main}, and $D_k$, $Z_{k+1}$ and $\kappa$ defined for the perturbed system, fix $k \ge 0$ and let $\widetilde{X}$ be the unperturbed controlled particle system on $[kT, (k+1)T]$, with $\widetilde{X}_{kT} = X_{kT}$, the same Brownian motions and empirical measure $\widetilde\mu^N_t$.
    It is a measurable function of $X_{kT}$ and of the Brownian increments after $kT$, which are independent of $\mathscr{F}_{kT}$.
    Lift both systems to $(\R^d)^N$, starting from the same point at time $kT$, and set $S(t) \coloneqq \max_i|X^i_t - \widetilde{X}^i_t|$.
    Since $\Wone(\mu^N_t, \widetilde\mu^N_t) \le S(t)$, the bound $M_\star$ of Lem.~\ref{lem:feedback-extension} and~\eqref{eq:drift-W1-lipschitz} give $S(t) \le \int_{kT}^t(\Lambda S(s) + \bar{r}) \,ds$ a.s., and Gronwall's inequality gives for $t \in [kT, (k+1)T]$,
    \begin{equation}
        \label{eq:pathwise-perturbation}
        \Wtwo(\mu^N_t,\widetilde\mu^N_t) \le S(t) \le \bar{r}\,b_T,
    \end{equation}
    with $b_T \coloneqq (e^{\Lambda T} - 1)/\Lambda$.
    Since Lem.~\ref{lem:conditional-consistency} is uniform in the initial configuration, \eqref{eq:pathwise-perturbation} and Minkowski's inequality give~\eqref{eq:conditional-consistency-restart} on this block with $(a_N + b_T\bar{r})^2$ on the right-hand side.
    Choose $c_r \coloneqq (1-q) R/(4b_T)$ and increase $N_0$ so that $a_N \le (1-q) R/4$ for $N \ge N_0$.
    Then, on $\{\kappa = k + 1\}$, \eqref{eq:stopped-distance-recurrence} and~\eqref{eq:pathwise-perturbation} give
    \[
    \begin{aligned}
        \Wtwo(\widetilde\mu^N_{(k+1)T}, S_T^\Pi\mu^N_{kT}) &> (1-q)R - b_T \bar{r} \\
        &\ge a_N + (1-q)R/2.
    \end{aligned}
    \]
    Hence Lem.~\ref{lem:block-diff-concentration}, applied conditionally on $\mathscr{F}_{kT}$ to the unperturbed system, gives~\eqref{eq:grid-exit-probability} with the same $c$.
    We now repeat the proof of Thm.~\ref{thm:main} with $a_N + b_T\bar{r}$ in place of $a_N$ in the recursion for $Y_k$ and between block endpoints.
    This adds $B_T b_T \bar{r}$ to the bound before squaring, which gives~\eqref{eq:robust-bound} with $C \coloneqq 3\max\{e^{2(\Lambda + \gamma)T}, J_T^2, B_T^2 b_T^2\}$.
    \qed
\end{pf*}

\section{Conclusion}
\label{sec:conclusion}

We showed that a feedback designed on the mean-field model can be applied to the agents through finitely many empirical moments, and that it keeps the designed rate up to the sampling error for times exponentially long in $N$.
This guarantee extends to every feedback that is linear in finitely many moments and stabilizes the mean-field equation locally.
In the simulations, four moments suffice to keep the ring formation, with a performance comparable to that of a tuned density feedback at similar control effort.
In the opinion example, an open-loop optimal control keeps the agents near the target only for a time that appears to grow like $\log N$.
However, our result is local, and its horizon, exponential in $N$, cannot in general be infinite.
The perturbations in Thm.~\ref{thm:robust} must be bounded, which excludes white noise on the broadcast moments, and the design needs the model, including the noise level $\sigma$.
Finally, the analysis assumes a periodic domain and a first-order model, which we aim to extend.

\begin{ack}
    DK is supported by the Air Force Office of Scientific Research under award number FA8655-26-1-B011.
    LM is funded by the Roth Scholarship at Imperial College London with travel funds from ICL-CNRS.
    GP is partially supported by an ERC-EPSRC Frontier Research Guarantee through Grant No. EP/X038645, ERC Advanced Grant No. 247031 and a Leverhulme Trust Senior Research Fellowship, SRF\textbackslash{}R1\textbackslash{}241055.
\end{ack}

\section*{Data availability and Declaration of AI use}

The code that reproduces all simulations and figures is available at \url{https://github.com/lucasmoschen/feedback-control-gradient-flows}.
During the preparation of this work, the authors used Claude Opus 5.5 (Anthropic) to edit the text, check the proofs, search the literature, and write the simulation code. After using this tool, the authors reviewed and edited the content as needed and take full responsibility for the content of the published article.

\bibliographystyle{abbrv}
\bibliography{refs}

\appendix

\section{Proofs of the auxiliary results}
\label{app:proofs}

\begin{pf*}{Proof of Lemma~\ref{lem:feedback-extension}.}
    We have $V, W \in C^2(\T^d)$, and $e_j \in C^2(\T^d)$ for $j \in \Sigma_\delta$.
    As noted in Sec.~\ref{sec:design}, $|z_j(\mu)| \le \|e_j\|_{L^\infty}$, so $\|G[\mu]\|_{W^{1,\infty}} \le \sum_{j} \pi_j \|e_j\|_{L^\infty} \|e_j\|_{W^{2,\infty}}$ uniformly in $\mu$.
    Kantorovich--Rubinstein duality gives $\sup_x |\int\nabla W(x-y)\,d(\mu-\eta)(y)| \le \|\nabla^2 W\|_{L^\infty} \Wone(\mu,\eta)$ and $|z_j(\mu) - z_j(\eta)| \le \|\nabla e_j\|_{L^\infty} \Wone(\mu,\eta)$, whence~\eqref{eq:drift-W1-lipschitz} with $L_\star = \|\nabla^2 W\|_{L^\infty} + \sum_j \pi_j \|\nabla e_j\|_{L^\infty}^2$.
    Since $z_j(\mu) = \int e_j \, d\mu$, we have $b_\delta(x,\mu) = \int (K_\delta(x,y) - \nabla V(x)) \, d\mu(y)$ with the bounded Lipschitz kernel $K_\delta(x,y) \coloneqq -\nabla W(x-y) - \sum_{j} \pi_j e_j(y) \nabla e_j(x)$.
    Hence~\cite[Thm.~1.1]{Sznitman1991}, applied to the periodic lift, gives the well-posedness of~\eqref{eq:closed-loop-MV-SDE}, and the particle system has a globally Lipschitz drift.
    For~\eqref{eq:finite-time-lipschitz}, let $X$ and $Y$ solve~\eqref{eq:closed-loop-MV-SDE} with the same Brownian motion, from lifts to $\R^d$ of an optimal $\Wtwo$ coupling of $\mu$ and $\eta$ chosen so that $\E|X_0 - Y_0|^2 = \Wtwo^2(\mu,\eta)$.
    Therefore, $\frac{d}{dt} |X_t - Y_t| \le M_\star |X_t - Y_t| + L_\star \Wone(S_t^\Pi\mu, S_t^\Pi\eta)$ for almost every $t$.
    Since $\Wone(S_t^\Pi\mu, S_t^\Pi\eta) \le (\E|X_t - Y_t|^2)^{1/2}$, Cauchy--Schwarz gives $\frac{d}{dt}\E|X_t - Y_t|^2 \le 2\Lambda \E|X_t - Y_t|^2$, and Gronwall's inequality concludes.
    \qed
\end{pf*}

\begin{pf*}{Proof of Lemma~\ref{lem:conditional-consistency}.}
    Fix $\mathbf{x} \in (\T^d)^N$ and set $\nu_t \coloneqq S_t^\Pi\mu^N_{\mathbf{x}}$.
    Let $\bar{X}^i$ solve the frozen equation $d\bar{X}^i_t = b_\delta(\bar{X}^i_t, \nu_t) \, dt + \sqrt{2\sigma} \, dB^i_t$ with $\bar{X}^i_0 = x_i$ and the Brownian motion of $X^{i,\mathbf{x}}$, and set $\nu^i_t \coloneqq \Law(\bar{X}^i_t)$ and $\bar\mu^N_t \coloneqq N^{-1}\sum_i\delta_{\bar{X}^i_t}$.
    We first estimate the sampling error of the independent $\bar{X}^i_t$.
    Let $\mathcal{P}_\ell$ be the partition of $(0,1]^d$ into $2^{d\ell}$ cubes of side $2^{-\ell}$.
    Since the distance of $\T^d$ is at most the Euclidean distance on $(0,1]^d$, \cite[Lem.~5]{FournierGuillin2015} also holds on $\T^d$ and gives $\Wtwo^2(\mu, \nu) \le C \sum_{\ell \ge 1} 2^{-2\ell} \sum_{F \in \mathcal{P}_\ell} |\mu(F) - \nu(F)|$.
    The $\bar{X}^i_t$ are independent, and $N^{-1}\sum_i\nu^i_t = \nu_t$, since $\nu_t$ is the law of the frozen equation started from $\mu^N_{\mathbf{x}} = N^{-1}\sum_i\delta_{x_i}$.
    Hence $\E\bar\mu^N_t(F) = \nu_t(F)$ and $\operatorname{Var}(\bar\mu^N_t(F)) \le \nu_t(F)/N$, so Cauchy--Schwarz gives $\sum_{F \in \mathcal{P}_\ell} \E|\bar\mu^N_t(F) - \nu_t(F)| \le \min\{2, 2^{\ell d/2} N^{-1/2}\}$.
    Summing over $\ell$ yields $\left(\E\Wtwo^2(\bar\mu^N_t, \nu_t)\right)^{1/2} \le h_N \coloneqq \sqrt{C_d \beta_d(N)}$, with $C_d$ depending only on $d$.

    Lift both systems to $(\R^d)^N$, starting from the same point at time $0$, and set $S(t) \coloneqq \max_i |X^{i,\mathbf{x}}_t - \bar{X}^i_t|$.
    Coupling the particles with the same index gives $\Wone(\mu^{N,\mathbf{x}}_t, \nu_t) \le \Wtwo(\mu^{N,\mathbf{x}}_t, \nu_t) \le S(t) + \Wtwo(\bar\mu^N_t, \nu_t)$, so Lem.~\ref{lem:feedback-extension} and Gronwall's inequality give
    \[
    S(t) \le L_\star \int_0^t e^{\Lambda(t-s)} \,\Wtwo(\bar\mu^N_s, \nu_s) \, ds.
    \]
    Hence $(\E S(t)^2)^{1/2} \le L_\star b_T h_N$ for $t \le T$ by Minkowski's inequality, with $b_T = (e^{\Lambda T}-1)/\Lambda$ as in~\eqref{eq:pathwise-perturbation}.
    The second inequality then gives $(\E\Wtwo^2(\mu^{N,\mathbf{x}}_t, \nu_t))^{1/2} \le (1 + L_\star b_T)h_N$, which is~\eqref{eq:conditional-consistency} with $C_T \coloneqq C_d(1 + L_\star b_T)^2$.
    The particle system restarted at time $s$ is a measurable function of its configuration at $s$ and of the Brownian increments after $s$, which are independent of $\mathscr{F}_s$, so the uniformity in $\mathbf{x}$ gives~\eqref{eq:conditional-consistency-restart} a.s.
    \qed
\end{pf*}

\begin{pf*}{Proof of Lemma~\ref{lem:block-diff-concentration}.}
    Fix $\mathbf{x} \in (\T^d)^N$ and write $F \coloneqq \Wtwo(\mu_T^{N,\mathbf{x}}, S_T^\Pi \mu^N_{\mathbf{x}})$.
    By Lem.~\ref{lem:conditional-consistency}, $\E[F] \le \sqrt{C_T\beta_d(N)}$, so it suffices to show that $\mathbb{P}(F - \E[F] \ge \epsilon) \le e^{-c_T N \epsilon^2}$, uniformly in $\mathbf{x}$.
    Lifted to $(\R^d)^N$ from a lift of $\mathbf{x}$, the particles satisfy $d\widetilde{X}^i_t = b_\delta(\widetilde{X}^i_t, \mu^N_{\widetilde{\mathbf{X}}_t}) \, dt + \sqrt{2\sigma} \, dB^i_t$.
    By Lem.~\ref{lem:feedback-extension} and Cauchy--Schwarz, the drift $\mathbf{b}_N$ of $\widetilde{\mathbf{X}}$ on $(\R^d)^N$ is $C^1$ with $\|D\mathbf{b}_N\| \le \Lambda$.
    Hence, by~\cite[Prop.~5.4 and Lem.~2.1]{DjelloutGuillinWu2004}, the law of $\widetilde{\mathbf{X}}$ on $C([0,T]; \R^{dN})$ satisfies $\Wtwo^{d_H}(\mathbb{Q}, \cdot)^2 \le 4\sigma\alpha_T^2 \mathcal{H}(\mathbb{Q}\,|\,\cdot)$ for every probability measure $\mathbb{Q}$.
    Here, $\mathcal{H}$ is the relative entropy, $\alpha_T^2 \coloneqq 2 + e^{2\Lambda T}$, and $\Wtwo^{d_H}$ is the Wasserstein distance associated with the Cameron--Martin metric $d_H$, with $d_H(\omega,\omega') \coloneqq \|\dot\omega - \dot\omega'\|_{L^2(0,T)}$ if $\omega - \omega'$ is absolutely continuous and vanishes at $t = 0$, and $+\infty$ otherwise.
    Moreover, $F = \Psi(\widetilde{\mathbf{X}})$ with $\Psi(\omega) \coloneqq \Wtwo(N^{-1}\sum_i \delta_{\omega_i(T)}, S_T^\Pi \mu^N_{\mathbf{x}})$, where $\omega_i(T)$ is projected onto $\T^d$.
    Since $|\omega_i(T) - \omega'_i(T)| \le \sqrt{T}\,\|\dot\omega_i - \dot\omega'_i\|_{L^2(0,T)}$, the map $\Psi$ is $\sqrt{T/N}$-Lipschitz for $d_H$.
    Since $\Psi$ is also bounded, Thm.~1.1 and Rem.~5.12(b.1) of the same paper turn the transport inequality into $\mathbb{P}(F - \E[F] \ge \epsilon) \le \exp(-N\epsilon^2/(4\sigma\alpha_T^2T))$.
    Conditionally on $\mathscr{F}_{kT}$, the configuration at time $kT$ is fixed and the later Brownian increments are independent of $\mathscr{F}_{kT}$, so the same argument proves~\eqref{eq:conditional-block-defect-concentration}.
    \qed
\end{pf*}

\begin{pf*}{Proof of Proposition~\ref{prop:smoothing}.}
    Write $\mu_t \coloneqq S_t^\Pi \mu$, $b_t \coloneqq b_\delta(\cdot, \mu_t)$ and $\bar{b} \coloneqq b_\delta(\cdot, \bar\mu)$.
    Since $z_j(\bar\mu) = 0$, $\bar\mu$ is stationary for the closed-loop dynamics.
    Hence~\eqref{eq:finite-time-lipschitz} with $\eta = \bar\mu$ gives
    \begin{equation}
        \label{eq:closed-loop-growth}
        \Wone(\mu_t,\bar\mu) \le \Wtwo(\mu_t,\bar\mu) \le e^{\Lambda t}\Wtwo(\mu,\bar\mu).
    \end{equation}
    Set $y_s \coloneqq \mu_s - \bar\mu$, $g_s \coloneqq (b_s - \bar{b})\bar\mu$, $H_h \coloneqq e^{\sigma h\Delta}$ and $\langle f,y\rangle \coloneqq \int f \, dy$.
    For $f \in C^\infty(\T^d)$ and $0 < t \le \tau$, testing the forward equations of $\mu_s$ and $\bar\mu$ against $H_{t-s}f$ gives
    \[
    \begin{aligned}
        \langle f, y_t \rangle &= \langle H_t f,y_0 \rangle + \int_0^t \int g_s \cdot \nabla H_{t-s} f \, dx \, ds \\
        &\quad + \int_0^t \langle b_s \cdot \nabla H_{t-s}f, y_s\rangle \, ds.
    \end{aligned}
    \]
    Differentiating the periodized Gaussian gives $|\nabla H_h f| \le K h^{-1/2} H_{2h} |f|$, with $K$ depending only on $d$ and $\sigma$, so this identity extends to continuous $f$ by uniform approximation.
    To iterate its last term, set $P^0_{s,t} \coloneqq H_{t-s}$ and $P^{n+1}_{s,t} f \coloneqq \int_s^t H_{r-s} (b_r \cdot \nabla P^n_{r,t} f) \, dr$.
    Let $h \coloneqq t - s > 0$.
    By induction from the bound above, the semigroup property and the beta function $\mathrm{B}(\frac{1}{2}, \frac{n+1}{2})$ give
    \[
    |\nabla P^n_{s,t} f| \le \frac{(K\sqrt{\pi})^{n+1} M_\star^n h^{(n-1)/2}}{\Gamma((n+1)/2)} H_{2h} |f|.
    \]
    After $n$ substitutions, Fubini's theorem replaces $H$ by $\sum_{j=0}^n P^j$ in the first two terms and by $P^n$ in the last, which tends to zero since $\|y_s\|_{\rm TV} \le 2$.
    Moreover, $\sum_{j \ge 0}|\nabla P^j_{s,t} f| \le K_\tau h^{-1/2} H_{2h} |f|$, with $K_\tau$ depending only on $d$, $\sigma$, $M_\star$ and $\tau$.
    The kernel of $H_{2\tau}$ is bounded, so $K'_\tau \coloneqq \|H_{2\tau}\|_{L^2 \to  L^\infty}$ is finite and depends only on $d$, $\sigma$ and $\tau$.
    At $t = \tau$, the Kantorovich--Rubinstein duality and $\Wone \le \Wtwo$ then bound the first term by $K_\tau K'_\tau \tau^{-1/2} \|f\|_{L^2} \Wtwo(\mu, \bar\mu)$.
    By~\eqref{eq:drift-W1-lipschitz} and~\eqref{eq:closed-loop-growth}, $\|g_s\|_{L^2} \le L_\star e^{\Lambda\tau}\|\bar\mu\|_{L^\infty}\Wtwo(\mu,\bar\mu)$, so the $L^2$ contractivity of $H_{2h}$ bounds the second term by $2K_\tau\sqrt{\tau}L_\star e^{\Lambda\tau}\|\bar\mu\|_{L^\infty}\|f\|_{L^2}\Wtwo(\mu,\bar\mu)$.
    Set $C_\tau \coloneqq K_\tau \left(K'_\tau\tau^{-1/2} + 2\sqrt{\tau} L_\star e^{\Lambda\tau} \|\bar\mu\|_{L^\infty}\right)$.
    Therefore $|\int f\,d(S_\tau^\Pi\mu - \bar\mu)| \le C_\tau \Wtwo(\mu, \bar\mu) \|f\|_{L^2}$ for every $f \in C^\infty(\T^d)$, and the Riesz representation theorem shows that $S_\tau^\Pi \mu - \bar\mu$ has a density with $L^2$ norm at most $C_\tau \Wtwo(\mu, \bar\mu)$.
    \qed
\end{pf*}

\begin{pf*}{Proof of Proposition~\ref{prop:local}.}
    Let $L^2_0$ be the space of functions in $L^2(\T^d)$ that integrate to zero.
    For $\nu \in L^2_0$, set $\xi \coloneqq \rieszmap[\bar\mu]^{-1}\nu$, so that $\|\nu\|_{\mathcal{X}'} = \|\xi\|_{\mathcal{X}}$ and $\int \varphi \nu \, dx = \langle \varphi, \xi \rangle_{\mathcal{X}}$ for every $\varphi \in \mathcal{X}$, and define
    \[
    q(\nu) \coloneqq \sigma \int \frac{\nu^2}{\bar\mu} \, dx + \int (W * \nu) \, \nu \, dx.
    \]
    In what follows, $C$ denotes a constant independent of $\nu$ and $t$, which may change from line to line.

    For every $\varphi \in \mathcal{X}$, $|\int \varphi \nu \, dx| \le \|\varphi\|_{\mathcal{X}} \|\nu\|_{\mathcal{X}'}$.
    Taking $\varphi = v \cdot \nabla W(x - \cdot)$ with $x \in \T^d$ and $|v| = 1$, we obtain $\|\nabla W * \nu\|_{L^\infty} \le \|\nabla^2 W\|_{L^\infty} \|\nu\|_{\mathcal{X}'}$.
    Since $\bar\mu$ is a probability density, $\|W * \nu\|_{\mathcal{X}}$ satisfies the same bound, and taking $\varphi = W * \nu$ gives $|\int (W * \nu) \nu \, dx| \le \|\nabla^2 W\|_{L^\infty} \|\nu\|_{\mathcal{X}'}^2$.
    Since also $\int \nu^2/\bar\mu \, dx \ge \|\bar\mu\|_{L^\infty}^{-1} \|\nu\|_{L^2}^2$, we have
    \begin{equation}
        \label{eq:q-coercive}
        q(\nu) \ge c_0 \|\nu\|_{L^2}^2 - C_0 \|\nu\|_{\mathcal{X}'}^2,
    \end{equation}
    with $c_0 \coloneqq \sigma \|\bar\mu\|_{L^\infty}^{-1}$ and $C_0 \coloneqq \|\nabla^2 W\|_{L^\infty}$.
    By~\eqref{eq:stationary-density}, $\sigma\nabla\bar\mu = -\bar\mu\nabla\Phi$, and integrating by parts gives $q(\rieszmap[\bar\mu]\varphi) = a(\varphi,\varphi)$ for $\varphi \in C^\infty(\T^d)$.
    This identity extends to $\varphi \in H^2(\T^d)$ by density, since both sides are continuous in $H^2(\T^d)$.
    By elliptic regularity, $\rieszmap[\bar\mu]$ is an isomorphism from $\dot{H}^2(\T^d)$ onto $L^2_0$.
    Hence, by~\eqref{eq:q-coercive}, $a$ is closed on $\dot{H}^2(\T^d)$ and bounded from below, and by the compact embedding of $L^2_0$ in $\mathcal{X}'$, $A$ has compact resolvent.
    With $\nu_k \coloneqq \rieszmap[\bar\mu] e_k$, the equation $A e_k = \lambda_k e_k$ reads $\sigma \nu_k / \bar\mu + W * \nu_k = \lambda_k e_k + c_k$ for a constant $c_k$.
    Since $W * \nu_k \in C^2(\T^d)$ and $-\nabla \cdot (\bar\mu \nabla e_k) = \nu_k$, $L^p$ elliptic regularity~\cite[Ch.~9]{GilbargTrudinger2001}, applied iteratively from $e_k \in H^1(\T^d)$, gives $e_k \in W^{3,p}(\T^d)$ for every $p < \infty$, so $e_k \in C^2(\T^d)$.

    Now, let $z_k \coloneqq \int e_k \nu \, dx$.
    Since $(\nu_k)$ is an orthonormal basis of $\mathcal{X}'$, $\|\nu\|_{\mathcal{X}'}^2 = \sum_k z_k^2$ and $q(\nu) = \sum_k \lambda_k z_k^2$, and the definition of $r_k$ gives
    \begin{equation}
        \label{eq:q-gap}
        q_\Pi(\nu) \coloneqq q(\nu) + \sum_{j \in \Sigma_\delta} \pi_j z_j^2 = \sum_k r_k z_k^2 \ge \lambda_\Pi \|\nu\|_{\mathcal{X}'}^2.
    \end{equation}
    Fix $\gamma_1 < \gamma_2 < \lambda_\Pi$.
    Since $q_\Pi \ge q$, a convex combination of~\eqref{eq:q-coercive} and~\eqref{eq:q-gap} gives $c_1 > 0$ with
    \begin{equation}
        \label{eq:q-combined}
        q_\Pi(\nu) \ge \gamma_2 \|\nu\|_{\mathcal{X}'}^2 + c_1 \|\nu\|_{L^2}^2.
    \end{equation}

    Let $\mu$ be a probability density in $L^2(\T^d)$, and set $\mu_t \coloneqq S_t^\Pi \mu$, $\nu_t \coloneqq \mu_t - \bar\mu$ and $\xi_t \coloneqq \rieszmap[\bar\mu]^{-1}\nu_t$.
    The Fokker--Planck equation with the bounded drift $b_\delta(\cdot, \mu_t)$ has a weak solution from $\mu$ in $C([0,T]; L^2) \cap L^2(0,T; H^1)$ for every $T > 0$.
    This solution is $\mu_t$, by the duality argument in the proof of Prop.~\ref{prop:smoothing} applied to the difference of two solutions.
    Since $\bar\mu$ is stationary, $\nu_t$ therefore solves
    \begin{equation*}
        \begin{aligned}
        \partial_t \nu_t &= \nabla \cdot \Bigl(\bar\mu \nabla \Bigl( \sigma \frac{\nu_t}{\bar\mu} + W * \nu_t + \sum_{j \in \Sigma_\delta} \pi_j z_j(\mu_t) e_j \Bigr)\Bigr) \\
        &\quad + \nabla \cdot (\nu_t F_t), \qquad F_t \coloneqq \nabla W * \nu_t + G[\mu_t].
        \end{aligned}
    \end{equation*}
    Set $y(t) \coloneqq \|\nu_t\|_{\mathcal{X}'}^2$.
    Testing with $\xi_t$ gives, for a.e. $t$,
    \[
    \frac{1}{2} y'(t) = \langle \partial_t \nu_t, \xi_t \rangle = -q_\Pi(\nu_t) - \int \nu_t F_t \cdot \nabla \xi_t \, dx.
    \]
    Since $|z_j(\mu_t)| \le \|\nu_t\|_{\mathcal{X}'}$, we have $\|F_t\|_{L^\infty} \le C \|\nu_t\|_{\mathcal{X}'}$, so the last term is at most $C \|\nu_t\|_{L^2} \, y(t) \le c_1 \|\nu_t\|_{L^2}^2 + C_2 \, y(t)^2$.
    By~\eqref{eq:q-combined}, $y' \le -2(\gamma_2 - C_2 y) y$.
    If $C_2 \, y(0) \le \gamma_2 - \gamma_1$, then $y$ is nonincreasing, and $y(t) \le e^{-2\gamma_1 t} y(0)$ for all $t \ge 0$.
    By the Poincar\'e inequality, $y(0) \le C \|\mu - \bar\mu\|_{L^2}^2$, so this condition holds when $\|\mu - \bar\mu\|_{L^2} \le \varepsilon_{\gamma_1}$ for $\varepsilon_{\gamma_1}$ small enough.
    Finally, $\Wtwo(\mu_t, \bar\mu) \le 2 \|\mu_t - \bar\mu\|_{\mathcal{X}'}$ by~\cite[Thm.~2.1]{Peyre2018}, which gives~\eqref{eq:local-stabilization-arbitrary-rate}.
    \qed
\end{pf*}

\end{document}